\documentclass{amsproc}

\usepackage{amssymb}
\usepackage{amsmath}
\usepackage{hyperref}
\usepackage{xcolor}
\usepackage{verbatim}

\title{A note on IYB groups}
\author{Rosa Cascella}
\author{Leandro Vendramin}
\date{}

\address[Cascella]{Dipartimento di Matematica e Applicazioni "Renato Caccioppoli", Università degli Studi di Napoli Federico II, Via Cinthia 26, 80126 Naples, Italy}
\email{rosa.cascella@unina.it}


\address[Vendramin]{Department of Mathematics and Data
Science, Vrije Universiteit Brussel, Pleinlaan 2, 1050 Brussels, Belgium}
\email{Leandro.Vendramin@vub.be}

\newcommand{\D}{\mathbb{D}}

\newcommand{\Aut}{\operatorname{Aut}}
\newcommand{\Sym}{\mathbb{S}}
\newcommand{\Syl}{\operatorname{Syl}}
\newcommand{\Hol}{\operatorname{Hol}}

\newcommand{\Stab}{\operatorname{Stab}}
\newcommand{\Hall}{\operatorname{Hall}}

\newtheorem{thm}{Theorem}[section]
\newtheorem{lem}[thm]{Lemma}
\newtheorem{pro}[thm]{Proposition}

\newtheorem{cor}[thm]{Corollary}

\newtheorem{rem}[thm]{Remark}

\makeatother

\begin{document}

\begin{abstract}
    We show that the smallest solvable group that is not IYB, that is,
    not the permutation group of a finite involutive non-degenerate
    set-theoretic solution to the Yang--Baxter equation, has order 384.
    We also give another example of order 1944. Our proofs use a local criterion for being IYB in terms of
    Hall subgroups.
\end{abstract}

\maketitle

\section{Introduction}

Etingof, Schedler and Soloviev~\cite{zbMATH01425260} proved that the
permutation group of a finite involutive non-degenerate set-theoretic
solution of the Yang--Baxter equation is solvable. Groups isomorphic
to such permutation groups are called \emph{IYB groups}. Since the
late 2000s, there has been considerable interest in determining which
finite solvable groups are IYB; see for example
\cite{zbMATH06588430,arXiv:2502.14805,zbMATH06228473,arXiv:2611.13792,arXiv:2611.11451,zbMATH08222139}.

Building on an idea of Rump~\cite{zbMATH06440465},
Bachiller~\cite{zbMATH06548219} showed that 
there is a group of order $23^{10}$, exponent $23$ and nilpotency
class $9$ that is not IYB.
The construction is far from elementary: it relies on
the Lazard correspondence, and on a family of $10$-dimensional nilpotent
Lie algebras due to Burde~\cite{zbMATH00958514}. 
It is therefore natural to ask for a small solvable group 
with an elementary proof that it is not IYB;
see~\cite[Remark~4.3]{zbMATH06548219}.
More ambitiously, one
may ask for a smallest such group.
In this short note, we provide an answer: 

\begin{thm}
\label{thm:384}
    The smallest order of a solvable group that is not IYB is 384.
\end{thm}

Ced\'o and Okni\'nski asked whether a finite solvable group with IYB
Sylow subgroups must itself be IYB~\cite[Question~1.1]{arXiv:2502.14805}.
Gong~\cite{arXiv:2611.13792} gave a counterexample, and our example shows that
the smallest possible order is 384.

To prove Theorem~\ref{thm:384}, we develop a local criterion for the
IYB property (Theorem~\ref{thm:main}), which extends a result of
Eisele~\cite{zbMATH06228473}. 
This criterion is related to Bachiller's matched-product construction
\cite[Section~4]{zbMATH06846323} and to the characterization of skew
bracoids containing a brace in~\cite{arXiv:2404.15929}.
By the existing literature and our criterion, the smallest candidate orders 
are $192$, $320$ and $384$. Using a computer calculation  
\cite{zbMATH01865510,GAP4} based on 
\cite[Proposition 2.3]{zbMATH06548219}
and our criterion, we show
that solvable groups of order $192$ or $320$ are IYB, while there
is a solvable group of order $384$ that is not IYB. 
Hence $384$ is the
smallest order of a solvable group that is not IYB. The \textsf{GAP} computer
code is freely available 
at \href{https://github.com/vendramin/IYB}{https://github.com/vendramin/IYB}
with DOI number \verb+10.5281/zenodo.24935830+.

\section{Preliminaries}

\subsection{Involutive Yang--Baxter groups}

In this note, all groups are finite. 
A group is \emph{IYB} if it is isomorphic to the
permutation group of a finite involutive non-degenerate set-theoretic solution
of the Yang--Baxter equation. By~\cite[Theorem 2.15]{zbMATH01425260}, 
IYB groups are solvable.

A \emph{brace}~\cite{zbMATH05118810} is a triple $(A,+,\cdot)$, where $(A,+)$
is an abelian group, $(A,\cdot)$ is a group, and 
$a(b+c)=ab-a+ac$ 
for 
all $a,b,c\in A$. The map $\lambda\colon(A,\cdot)\to\Aut(A,+)$,
$\lambda_a(b)=-a+ab$, is a group homomorphism. A \emph{left ideal} is a
subgroup $I$ of $(A,+)$ with $\lambda_a(I)\subseteq I$ for all $a\in A$. Every
left ideal is a subgroup of $(A,\cdot)$, and $aI=a+I$ for all $a\in A$.
Characteristic subgroups of $(A,+)$ are left ideals. 
% We write 
% \[
% \Fix(A)=\{a\in
% A:\lambda_x(a)=a\text{ for all }x\in A\}.
% \]

For an abelian group $A$, the holomorph $\Hol(A)=A\rtimes\Aut(A)$ acts on $A$
by $(a,f)(x)=a+f(x)$. A map $(\gamma,\rho)\colon G\to\Hol(A)$ is a group
homomorphism if and only if $\rho$ is a group homomorphism and $\gamma$ is a
$1$-cocycle, that is, 
\[
\gamma(gh)=\gamma(g)+\rho_g(\gamma(h))
\]
for all $g,h\in G$. 

A group $G$ is IYB if and only if $G$ is the multiplicative group of a
finite brace~\cite[Corollary~4.6]{zbMATH06289322}. Equivalently, there is a group
homomorphism $(\gamma,\rho)\colon G\to\Hol(A)$, with $A$ abelian and $\gamma$
bijective~\cite[Theorem~2.1]{zbMATH05706817}. 

% % \begin{defn}
% %     A group $G$ is \emph{IYB} if $G$ is isomorphic to the permutation
% %     group of a finite involutive non-degenerate solution of 
% %     the braid equation. 
% % \end{defn}

% % There are several equivalences~\cite[Theorem 2.1]{zbMATH05706817}. 

% % A \emph{brace} is a triple $(A,\circ,+)$ such that
% % $(A,\circ)$ is a group, $(A,+)$ is an abelian group, and 
% % \[
% % a\circ(b+c)=a\circ b-a+a\circ c
% % \]
% % holds for all $a,b,c\in A$. 
% % The notion goes back to Rump~\cite{zbMATH05118810}.

% % By \cite[Corollary 4.6]{zbMATH06289322}, a group 
% % $G$ is IYB if and only if $G$ is the multiplicative group
% % of a brace. 

% A group homomorphism $\varphi=(\gamma,\rho)\colon G\to\Hol(A)=A\rtimes\Aut(A)$ induces an affine
% action of $G$ on $A$ given by $g\cdot a=\gamma(g)+\rho_g(a)$. 

\subsection{A criterion}

Let $\pi$ be a set of primes and let $G$ be a finite group with
a Hall $\pi$-subgroup $H$ and a Hall $\pi'$-subgroup $K$. Since
$\gcd(|H|,|K|)=1$, $H\cap K=\{1\}$ and hence $G=HK$ because
$|HK|=|H||K|=|G|$. Decomposing $G$ into left cosets of $H$, one
obtains a group homomorphism
\begin{equation}
\label{eq:H_on_K}
    \alpha\colon H\to\Sym_K,\quad h\mapsto\alpha_h\colon K\to K,
    \quad x\mapsto k,
\end{equation}
where $k$ is the unique element of $K$ such that $hxH=kH$.
Similarly, decomposing $G$ into left cosets of $K$, one obtains
a group homomorphism
\begin{equation}
\label{eq:K_on_H}
    \beta\colon K\to\Sym_H,\quad k\mapsto\beta_k\colon H\to H,
    \quad y\mapsto h,
\end{equation}
where $h$ is the unique element of $H$ such that $kyK=hK$.

The actions $\alpha$ and $\beta$ are the left actions associated with
the exact factorizations $G=KH$ and $G=HK$, 
respectively, as in~\cite[Proposition~1.2]{zbMATH06497265}.

% \begin{thm}
% %\label{thm:main}
%     Let $p$ and $q$ be different primes and 
%     $G=PQ$ with $|P|=p^a$ and $|Q|=q^b$. Then $G$ is IYB 
%     if and only if every $\alpha_p\in\Aut(Q,+)$ and 
%     every $\beta_q\in\Aut(P,+)$. 
% \end{thm}

\begin{lem}
    \label{lem:local}
    Let $G=HK$ with $H\cap K=\{1\}$. 
    There is a brace with multiplicative group $K$ such
    that $\alpha_h\in\Aut(K,+)$ for all $h\in H$ if and 
    only if there are an abelian group $A$ 
    and 
    a group
    homomorphism $\varphi\colon G\to\Hol(A)$ 
    such that the induced action of $G$ on $A$ is 
    transitive and $H$ is the stabilizer of some point of $A$.
\end{lem}

\begin{rem}
    \label{rem:stab}
    In Lemma~\ref{lem:local}, we may always assume that $H=\Stab_G(0)$. Indeed, if 
    $\Stab_G(a)=H$, then 
    conjugating the action by the translation $x\mapsto x-a$, makes $H$ the stabilizer of $0$. 
\end{rem}

\begin{proof}
    Suppose first that $G$ acts transitively on $A$ by affine maps.
    By Remark~\ref{rem:stab}, we may assume that $H=\Stab_G(0)$. 
    By~\cite[Theorem~2.8]{zbMATH07766123}, this action makes $(G,A)$
    a skew bracoid. 
    Since $G=KH$ and $H\cap K=\{1\}$, the map
    $K\to A$, $k\mapsto k\cdot 0$, is bijective. Transport the addition
    of $A$ to $K$ by this bijection. By~\cite[Proposition~2.2,
    $(2)\implies(3)$]{arXiv:2404.15929}, this addition turns $K$ into 
    a brace. 
    Note that $1_K$ corresponds to $0$. Under this bijection,
    $h\cdot x=\alpha_h(x)$ for $h\in H$ and $x\in K$, since
    $hxH=\alpha_h(x)H$. As $h$ fixes $0$, the skew bracoid condition yields
    \[
        \alpha_h(x+y)
        =(h\cdot x)-(h\cdot 0)+(h\cdot y)
        =\alpha_h(x)+\alpha_h(y).
    \]
    Thus $\alpha_h\in\Aut(K,+)$.

    Conversely, identify $G/H$ with $K$ by $kH\mapsto k$. Then $K$ acts
    by left multiplication, which is affine since $kx=k+\lambda_k(x)$,
    and $H$ acts by additive automorphisms. Thus the action of $G=KH$
    on $G/H$ gives a homomorphism $G\to\Hol(K,+)$. This action is
    transitive, and the stabilizer of $1_K=0$ is $H$.
% This is the abelian case of~\cite[Proposition 2.2]{arXiv:2404.15929},
% using the holomorph description of skew bracoids in \cite[Theorem 2.8]{zbMATH07766123}.
% \textcolor{blue}{The skew bracoid condition yields 
% $\alpha_h(x+y)=h\cdot x-h\cdot 1+h\cdot y=\alpha_h(x)+\alpha_h(y)$.}
\end{proof}

\begin{lem}
\label{lem:more_than_two}
    Let $G$ be a finite group and $S_1,\dots,S_m$ be subgroups
    of $G$ such that $S_1\cap\cdots\cap S_m=\{1\}$ 
    and $|G:S_1|\cdots|G:S_m|=|G|$. Assume that
    each $G/S_i$ is an abelian group 
    with zero $S_i$ such that  
    \[
    g(xS_i+yS_i)=gxS_i-gS_i+gyS_i.
    \]
    Then $G$ is IYB. 
\end{lem}

\begin{proof}
    Let $\gamma\colon G\to\prod_{i=1}^m G/S_i$, $g\mapsto (gS_1,\dots,gS_m)$. The map $\gamma$ is injective: if 
    $\gamma(g)=\gamma(g_1)$, then 
    $g_1^{-1}g\in S_1\cap\cdots\cap S_m=\{1\}$ 
    and hence $g=g_1$. Since $\prod_{i=1}^m|G/S_i|=|G|$, 
    $\gamma$ is surjective. Thus $G$ with the operation
    \[
    g+g_1=\gamma^{-1}(\gamma(g)+\gamma(g_1))
    \]
    is a group isomorphic to $\prod_{i=1}^m G/S_i$ with
    coordinate-wise addition. 
    
    We claim that $G$ is a brace. Note that 
    \[
    g\gamma(x)=g(xS_1,\dots,xS_m)=(gxS_1,\dots,gxS_m)=\gamma(gx)
    \]
    for all $g,x\in G$. Then 
    \begin{align*}
        \gamma(g(x+y))&=g\gamma(x+y)=g(\gamma(x)+\gamma(y))\\
        &=g\gamma(x)-g\gamma(1)+g\gamma(y)
        =\gamma(gx)-\gamma(g)+\gamma(gy)
    \end{align*}
    for all $g,x,y\in G$. 
\end{proof}

\begin{thm}
\label{thm:main}
    Let $\pi$ be a set of primes and let $G$ be a finite group
    with a Hall $\pi$-subgroup $H$ and a Hall $\pi'$-subgroup $K$.
    Then $G$ is IYB if and only if there are braces with
    multiplicative groups $H$ and $K$ such that
    $\alpha_h\in\Aut(K,+)$ for all $h\in H$ and
    $\beta_k\in\Aut(H,+)$ for all $k\in K$.
\end{thm}

\begin{proof}
    Assume that $G$ is IYB. Decompose the additive 
    group of $G$ as $B\times C$, where $B\in\Hall_\pi(G,+)$ 
    and $C\in\Hall_{\pi'}(G,+)$. Let $p\colon G\to C$ be the
    projection. Then $G$ acts transitively on $C$ by 
    $g\cdot p(x)=p(gx)$. 
    Since $g\cdot 0=p(g)$, $\Stab_G(0)=B$. Thus $B\in\Hall_{\pi}(G)$. Since $G$
    is solvable, $H=xBx^{-1}$ for 
    some $x\in G$. Hence 
    $\Stab_G(x\cdot 0)=x\Stab_G(0)x^{-1}=H$. 
    By Lemma~\ref{lem:local}, 
    there exists a brace
    structure on $K$ 
    such that $\alpha_h\in\Aut(K,+)$
    for all $h\in H$. Similarly, 
    $H$ is a brace 
    such that $\beta_k\in\Aut(H,+)$
    for all $k\in K$.    
    % \textcolor{red}{Observe that for each $h$ in $H$ it holds that $h\cdot 0=0$, and so $H\subseteq \Stab_G(0)$. Moreover, since $\Stab_G(0)\cap C=\{0\}$, $|\Stab_G(0)|\leq |H|$. Thus $H=\Stab_G(0)$ and by Lemma~\ref{lem:local}, 
    % $K$ is a brace such that $\alpha_h\in\Aut(K,+)$ for every $h\in H$. Similarly, $H$ is a brace such that
    % $\beta_k\in\Aut(H,+)$ for every $k\in K$.}
    % {\color{blue}
    % Since $\gcd(|H|,|C|)=1$, the map $C\to C$, $c\mapsto |H|c$, 
    % is invertible. Let 
    % \[
    % a=\frac1{|H|}\sum_{h\in H}h\cdot 0.
    % \]
    % Then $h\cdot a=a$ for all $h\in H$, so $H\subseteq\Stab_G(a)$. Since 
    % \[
    % (G:\Stab_G(a))=\frac{|G|}{|C|}=|H|,
    % \]
    % it follows that $\Stab_G(a)=H$. By Lemma~\ref{lem:local}, 
    % $K$ is a brace such that every $\alpha_h\in\Aut(K,+)$. Similarly, $H$ is a brace such that
    % every $\beta_k\in\Aut(H,+)$.
    % }
    
    The converse follows from Lemma~\ref{lem:local}, applied to both $(H,K)$ and $(K,H)$, and Lemma~\ref{lem:more_than_two} with $S_1=H$ and $S_2=K$.
    % Let us prove the converse. 
    % By Lemma~\ref{lem:local}, there are
    % abelian groups $A$ and $B$ and group homomorphisms
    % \[ 
    % \varphi_A=(\gamma_A,\rho_A)\colon G\to\Hol(A),
    % \quad\varphi_B=(\gamma_B,\rho_B)\colon G\to\Hol(B)
    % \]
    % such that 
    % the induced actions of $G$ on $A$ and $B$ are transitive, with stabilizers of $0$ equal to $H$ and $K$, respectively. 
    % Let $\gamma=(\gamma_A,\gamma_B)\colon G\to A\times B$. Then $\gamma$ is an injective 
    % 1-cocycle for the diagonal action.
    % Since $|A||B|=|G|$, 
    % \[
    %     |A||B|=(G:H)(G:K)=|K||H|=|G|,
    % \]
%    $\gamma$ is bijective. Hence $G$ is IYB.
\end{proof}

% The following corollary also follows from the bijective-cocycle
% characterization of~\cite[Theorem~2.1]{zbMATH05706817}.

% \begin{rem}
% Theorem~\ref{thm:main} can also be deduced from 
% ~\cite[Theorem 4.2]{zbMATH06846323} and the matched-product
% construction of \cite[Theorem 6]{zbMATH07198616}. 
% \end{rem} 

\begin{rem}
When one Hall subgroup is normal, Theorem~\ref{thm:main} 
recovers Eisele's criterion~\cite[Proposition 2.3]{zbMATH06228473}.
\end{rem}

\begin{cor}
    \label{cor:coprime}
    Let $M$ and $N$ be normal subgroups of a finite
    group $G$ with $\gcd(|M|,|N|)=1$. If $G/M$ and 
    $G/N$ are IYB, then $G$ is IYB.
\end{cor}

\begin{proof}
    Since $\gcd(|N|,|M|)=1$, $N\cap M=\{1\}$. Then the canonical  
    map $G\to G/N\times G/M$ is injective. Since both $G/N$ and $G/M$ are solvable, 
    $G$ is solvable. 
    
    Let $\pi$ be the set of prime divisors of $|N|$. By 
    Hall's theorem, let $H\in\Hall_{\pi}(G)$ and $K\in\Hall_{\pi'}(G)$. 
    Since $N$ is a normal $\pi$-subgroup of $G$,  
    $HN$ is a $\pi$-subgroup containing $H$, so $N\subseteq H$. Similarly, $M\subseteq K$.  
    Let $p\colon G\to G/N$ be the canonical map. Then $p(H)\in\Hall_{\pi}(G/N)$, $p(K)\in\Hall_{\pi'}(G/N)$ 
    and $p(H)\cap p(K)=\{1\}$. Since $G/N$ is IYB, Theorem~\ref{thm:main} and Lemma~\ref{lem:local} imply that  
    there exist an abelian group $A$ and
    a group homomorphism $\varphi\colon G/N\to\Hol(A)$ 
    whose induced action is transitive and $\Stab_{G/N}(0)=p(H)$. The composition $\varphi p$ induces
    a transitive action of $G$ on $A$ with 
    $\Stab_G(0)=p^{-1}(p(H))=H$, as $N\subseteq H$. By Lemma~\ref{lem:local}, 
    there exists a brace structure 
    on $K$ such that $\alpha_h\in\Aut(K,+)$ for all $h\in H$. 

    Applying the same argument with $G/M$ with $H$ and $K$ interchanged, one gets that 
    $H$ is a brace with $\beta_k\in\Aut(H,+)$ for all $k\in K$. By Theorem~\ref{thm:main}, $G$ is IYB. 
\end{proof}

\subsection{An example of order 1944}

For a subgroup $H$ of
$G$ and $g\in G$, we write 
$C_H(g)=\{h\in H:gh=hg\}$. 
For $n\geq2$, let 
$\D_n=\langle r,s:r^n=s^2=1,srs=r^{-1}\rangle$ be
the dihedral group of $2n$ elements, and 
$C_n$ the cyclic group of order $n$. 
We write $S_{n,k}$ for the group with ID $(n,k)$.

\begin{lem}
    \label{lem:D8}
    Let $p>2$ and $G=P\rtimes\D_4$, where $P$ is a $p$-group.  
    Assume that 
    $C_P(r)=C_P(r^2)$ and $|C_P(s)|=|C_P(rs)|=p^2$. 
    If $G$ is IYB, then $C_P(s)\simeq C_P(rs)$. 
\end{lem}

\begin{proof}
    Since $G$ is IYB, Theorem \ref{thm:main} implies that $P$ is a brace and 
    conjugation by every element of $\D_4$ is additive. Indeed, since $P$ is normal in $G$, 
    \[ 
    xa\D_4=(xax^{-1})x\D_4=(xax^{-1})\D_4.
    \]
    
    Let $T$ be the additive homomorphism 
    $T\colon P\to P$, $T(x)=x+rxr^{-1}$. Then 
    $T$ is a group homomorphism. 
    If $T(x)=0$, then $rxr^{-1}=-x$, so $r^2xr^{-2}=x$.
    Thus $x\in C_P(r^2)=C_P(r)$ and $x=-x$. Since $|P|$ is odd,
    $x=0$ and $T$ is injective.
    If $x\in C_P(s)$, then $(rs)x(rs)^{-1}=rxr^{-1}$. 
    Thus $T(x)\in C_P(rs)$, as $rsr=s$. Since 
    $|C_P(rs)|=|C_P(s)|=p^2$, the restriction
    $T|_{C_P(s)}\colon C_P(s)\to C_P(rs)$ is bijective.  Both centralizers are subbraces. 
    By~\cite[Proposition~2.4]{zbMATH06430544}, the additive and
    multiplicative groups of a brace of order $p^2$ are isomorphic
    for odd $p$. Hence $C_P(s)\simeq C_P(rs)$.
\end{proof}

\begin{pro}
\label{pro:1944}
   The group $G=S_{1944,805}$ 
   is solvable and not IYB. 
\end{pro}

\begin{proof}
 Let $P$ be the group with generators $x,y,c,d,e$ and relations 
   \begin{gather*}
   x^3=y^3=c^3=d^3=e^3=[d,x]=[d,y]=[e,x]=[e,y]=1,\\
   [y,x]=c,\quad [c,x]=d,\quad [c,y]=e,
   \end{gather*}
   and let $\D_4=\langle r,s:r^4=s^2=1,\,srs=r^{-1}\rangle$ act on $P$ by
   \[
   rxr^{-1}=y^{-1},\quad ryr^{-1}=x,\quad sxs=x^{-1},\quad sys=y.
   \]
   Then $G=P\rtimes\D_4\simeq S_{1944,805}$, and 
   \[
        C_P(r)=C_P(r^2)\simeq C_3,\qquad
        C_P(s)\simeq C_3\times C_3,\qquad C_P(rs)\simeq C_9.
   \]
   Burnside's theorem implies that $G$ is solvable. 
   By Lemma~\ref{lem:D8}, $G$ is not IYB. 
\end{proof}

\section{Proof of Theorem~\ref{thm:384}}

% By Proposition~\ref{pro:1944}, a minimal counterexample 
% will have order smaller than 1944. 

% \begin{lem}
% \label{lem:candidates}
% Let $G$ be a finite solvable group of order at most 384. 
% If $G$ is not IYB, then $|G|\in\{192,320,384\}$.
% \end{lem}

% \begin{lem}\label{lem:candidates}
% Let $G$ be a finite solvable group of order $<384$.
% If $G$ is not IYB, then $G$ is isomorphic
% to one of the groups in Table~\ref{tab:candidates}.
% In particular, $|G|\in\{192,320,384\}$.
% \end{lem}

\begin{lem}\label{lem:candidates}
Let $G$ be a finite solvable group of order at most $384$.
If $G$ is not IYB, then either $|G|=384$ or $G\simeq S_{n,k}$
for one of the following pairs $(n,k)$:
\begin{align*}    
n &= 192, \qquad & k &\in \{180,181,183,187,945,947,948,950,953,954,\\
  &              &   &\phantom{\in \{}962,963,964,965,966,979,982,983,984,985,\\
  &              &   &\phantom{\in \{}986,987,988,989,990,1017,1018,1019,\\
  &              &   &\phantom{\in \{}1482,1483,1484,1485,1486,1491,1492,1494\},\\[2pt]
n &= 320,        & k &\in \{1581, 1582\}.
\end{align*}
In particular, $|G|\in\{192,320,384\}$.
\end{lem}

\begin{proof}
By \cite[Section~4]{zbMATH06228473}, all groups of prime-power order 
less than $384$ and all solvable groups of order at most $200$ are IYB, with the possible exception of groups of order $192$.
Let $G$ be
a solvable group with $|G|=192$ or $201\le|G|\le 383$ that is not of
prime-power order. Every proper subgroup and every proper quotient of
$G$ has order at most $191$, and hence is IYB.

We discard $G$ if one of the following holds:
\begin{enumerate}
    \item $G$ is nilpotent; then $G$ is the direct product of its Sylow
    subgroups, which are IYB; 
    \item $G$ has a non-trivial normal Hall subgroup of nilpotency class at most two;
    then $G$ is IYB by 
    \cite[Theorem~2.6]{zbMATH06228473};
    \item $O_p(G)\ne\{1\}$ and $O_q(G)\ne\{1\}$ for distinct primes $p$
    and $q$; then $G$ is IYB by Corollary~\ref{cor:coprime};
    \item $G$ has a nontrivial proper abelian normal subgroup with a
    complement; then $G$ is IYB by \cite[Theorem~3.3]{zbMATH05706817}.
\end{enumerate}
Using~\cite{zbMATH01865510,GAP4}, the groups satisfying none of
(1)--(4) are exactly those listed in the statement.
\end{proof}

\begin{lem}
\label{lem:trick}
    Let $G=PQ$ with $P$ and $Q$ subgroups such that $|P|=2^a$ and $|Q|=q\in\{3,5\}$. For an abelian $2$-group $B$ with
    $|B|=2^a$, the following are equivalent:
    \begin{enumerate}
        \item There is a brace with multiplicative group $G$ and additive
        group $B\times C_q$.
        \item $G/\operatorname{core}_G(Q)$ is isomorphic to a transitive subgroup of $\Hol(B)$.
    \end{enumerate}
\end{lem}

\begin{proof}
    Let us prove that $(1)\implies(2)$. The characteristic additive subgroup $C_q$ is a strong left ideal,
    so $G$ induces a transitive affine action on the quotient $B$
    by~\cite[Proposition~2.4 and Theorem~2.8]{zbMATH07766123}.
    A point stabilizer has order $q$ and hence is conjugate to $Q$. Thus the kernel is $\operatorname{core}_G(Q)$.

    Now we prove that $(2)\implies(1)$. 
    If $Q$ is normal in $G$, then $P\simeq G/Q$ acts regularly on $B$ and $P$ admits a brace with additive group
    $B$. Since $P$ acts by conjugation on the trivial brace $Q$, the semidirect
    product brace $Q\rtimes P$ has additive group isomorphic to $B\times C_q$.
    
    Assume then that $Q$ is not normal in $G$. Then $G$ acts transitively on $B$ and, without loss of generality 
    we may assume that $Q=\Stab_G(0)$. By Lemma \ref{lem:local}, $P$ is a brace with 
    additive group isomorphic to $B$. 
    Let $G$ act on $G/P$ by left multiplication and $\rho\colon G\to\Sym_{G/P}$ be the induced group homomorphism. 
    Then $|\rho(G)|$ divides both $|G/P|!$ and $|G|$. Let $n_q=|\Syl_q(\rho(G))|$. Then 
    $n_q\equiv1\bmod q$ and $n_q$ divides
    \[ 
    \begin{cases}
        2 & \text{if $q=3$},\\
        8 & \text{if $q=5$}.
    \end{cases}
    \]
    Thus $n_q=1$. Let $t\in G$ be such that $Q=\langle t\rangle$. Since $\ker\rho\subseteq P$, $\rho(t)$ has order $q$, 
    so $\langle\rho(t)\rangle$ is the unique Sylow $q$-subgroup of $\rho(G)$. For every $x\in P$, there
    exists $k\in\{1,\dots,q-1\}$ such that $\rho(xtx^{-1})=\rho(t^k)$. Then 
    $xt^iP=t^{ki}P$ for all $i\geq0$ and therefore $\alpha_x(t^i)=t^{ki}$.  
    Now the claim follows from the construction given in the proof of Theorem \ref{thm:main}.
\end{proof}

% \begin{lem}
% \label{lem:involution}
%    Let $A$ be an abelian group of order $2^n>1$, and let
%    $P$ be a regular subgroup of $\Hol(A)$. 
%    Then there is an involution $z\in P$ such that
%    $\eta(x)(z(0))=z(0)$ for all $x\in P$, where
%    $\eta\colon\Hol(A)\to\Aut(A)$ is the projection.
% \end{lem}

% \begin{lem}
% \label{lem:involution}
%    Let $A$ be a brace of order $2^n>1$. Then $\Fix(A)$ contains an involution of $(A,\cdot)$. 
% \end{lem}

% \begin{proof}
%     By~\cite[Proposition~4.4]{zbMATH07078888}, $A$ is 
%     left nilpotent. Then $\Fix(A)\ne\{0\}$ by~\cite[Corollary~2.27]{zbMATH07078888}. Since $\Fix(A)$ is a subgroup
%     of the additive group of $A$, there exists $0\ne a\in\Fix(A)$ 
%     such that $a+a=0$. Hence 
%     $a^2=a+\lambda_a(a)=a+a=0$. 
% \end{proof}

\begin{lem}
    \label{lem:192and320}
    Let $G$ be a group of order 192 or 320. Then $G$ is IYB. 
\end{lem}

% \begin{proof}
%     This 
%     follows from a computer
%     calculation using 
%     \cite{GAP4} and Lemma~\ref{lem:trick}; the calculation 
%     took four hours for groups of order 192, and 
%     less than one minute for order 320. 
% \end{proof}

\begin{proof}
    It is enough to consider the 36
    groups of order 192 and the two groups of order 320 listed in Lemma~\ref{lem:candidates}. 
    Each of them is of the form $G=PQ$ with $|P|=2^6$ and $|Q|=q\in\{3,5\}$.
    For each $G$, a computer calculation~\cite{GAP4} finds an abelian
    group $B$ of order $2^6$ such that $G/\operatorname{core}_G(Q)$ is
    isomorphic to a transitive subgroup of $\Hol(B)$. By
    Lemma~\ref{lem:trick}, $G$ is IYB. The calculation took four hours
    for groups of order 192, and less than one minute for order 320.
\end{proof}

\begin{pro}
\label{pro:384}
   The group $G=S_{384,569}$
   is solvable and not IYB. 
\end{pro}

% \begin{proof}
%     It follows from Lemma~\ref{lem:trick}; the 
%     calculation took 25 minutes. 
% \end{proof}

\begin{proof}
    By Burnside's theorem, $G$ is solvable. Let $Q\in\Syl_3(G)$. 
    Then $\operatorname{core}_G(Q)=\{1\}$. Every abelian group of order 384
    is of the form $B\times C_3$ with $|B|=2^7$. By Lemma~\ref{lem:trick},
    it is enough to show that $G$ is not isomorphic to a transitive
    subgroup of $\Hol(B)$ for each of the 15 abelian groups $B$ of order
    $2^7$. The computer 
    calculation took 25 minutes.
\end{proof}

Now Theorem~\ref{thm:384} follows immediately 
after combining Lemmas~\ref{lem:candidates} and \ref{lem:192and320}, 
and Proposition~\ref{pro:384}.

\subsection*{Use of AI}

GPT-6.2 Astra identified 384 as the smallest order
of a solvable non-IYB group. We asked Astra to extend Eisele's
result~\cite[Proposition 2.3]{zbMATH06228473} using Hall subgroups. Its output contained
a criterion related to Theorem~\ref{thm:main}, but the statement and
proof of this result are ours.
Proposition~\ref{pro:1944} is a
variation on an idea suggested by Astra. All proofs in this paper 
are due to the authors. 

\subsection*{Acknowledgments}
The first author is a member of GNSAGA (INdAM). 
This work is partially supported by Fonds voor Wetenschappelijk Onderzoek – Vlaanderen (FWO)   
Senior Research Projects G004124N and G043326N. 

\bibliographystyle{abbrv}
\bibliography{refs}

@misc{arXiv:2611.11451,
    author = {Meng, H. and Ballester-Bolinches, A. and Jim{\'e}nez-Seral, P.},
    title = {Finite soluble groups with {Sylow} subgroups of class at most two are {IYB}-groups},
    year = {2026},
    howpublished = {Preprint, {arXiv}:2611.11451 [math.{GR}] (2026)},
    url = {https://arxiv.org/abs/2611.11451},
    arXiv = {arXiv:2611.11451}
}

@article{zbMATH06497265,
 author = {Agore, Ana-Loredana and Militaru, Gigel},
 title = {Classifying complements for groups. {Applications}},
 fjournal = {Annales de l'Institut Fourier},
 journal = {Ann. Inst. Fourier},
 issn = {0373-0956},
 volume = {65},
 number = {3},
 pages = {1349--1365},
 year = {2015},
 language = {English},
 doi = {10.5802/aif.2958},
 zbMATH = {6497265},
 Zbl = {1372.20031}
}

@article{zbMATH01865510,
 author = {Besche, Hans Ulrich and Eick, Bettina and O'Brien, E. A.},
 title = {A millennium project: constructing small groups},
 fjournal = {International Journal of Algebra and Computation},
 journal = {Int. J. Algebra Comput.},
 issn = {0218-1967},
 volume = {12},
 number = {5},
 pages = {623--644},
 year = {2002},
 language = {English},
 doi = {10.1142/S0218196702001115},
 zbMATH = {1865510},
 Zbl = {1020.20013}
}

@misc{arXiv:2611.13792,
 author = {L{\"u} Gong},
 title = {A congruence-group counterexample to {Kourovka} {Problem} 21.7},
 year = {2026},
 howpublished = {Preprint, {arXiv}:2611.13792 [math.{GR}] (2026)},
 url = {https://arxiv.org/abs/2611.13792},
 arXiv = {arXiv:2611.13792}
}

@misc{arXiv:2404.15929,
 author = {Ilaria Colazzo and Alan Koch and Isabel Martin-Lyons and Paul J. Truman},
 title = {Skew bracoids containing a skew brace},
 howpublished = {J. Algebra Appl. (to appear), DOI:\verb+10.1142/S021949882650235X+},
 URL = {https://doi.org/10.1142/S021949882650235X},
 eprint = {https://doi.org/10.1142/S021949882650235X},
 url = {https://arxiv.org/abs/2404.15929},
 arXiv = {arXiv:2404.15929}
}

@article{zbMATH07766123,
 author = {Martin-Lyons, Isabel and Truman, Paul J.},
 title = {Skew bracoids},
 fjournal = {Journal of Algebra},
 journal = {J. Algebra},
 issn = {0021-8693},
 volume = {638},
 pages = {751--787},
 year = {2024},
 language = {English},
 doi = {10.1016/j.jalgebra.2023.10.005},
 zbMATH = {7766123},
 Zbl = {1529.20106}
}

@misc{arXiv:2502.14805,
    author = {Ferran Cedó and Jan Okniński},
    title = {New classes of {IYB} groups},
    year = {2025},
    howpublished = {Preprint, {arXiv}:2502.14805 [math.{GR}] (2025)},
    url = {https://arxiv.org/abs/2502.14805},
    arXiv = {arXiv:2502.14805}
}

@article{zbMATH01425260,
 author = {Etingof, Pavel and Schedler, Travis and Soloviev, Alexandre},
 title = {Set-theoretical solutions to the quantum {Yang}-{Baxter} equation},
 fjournal = {Duke Mathematical Journal},
 journal = {Duke Math. J.},
 issn = {0012-7094},
 volume = {100},
 number = {2},
 pages = {169--209},
 year = {1999},
 language = {English},
 doi = {10.1215/S0012-7094-99-10007-X},
 zbMATH = {1425260},
 Zbl = {0969.81030}
}

@article{zbMATH06228473,
    author = {Eisele, Florian},
    title = {On the {IYB}-property in some solvable groups.},
    fjournal = {Archiv der Mathematik},
    journal = {Arch. Math.},
    issn = {0003-889X},
    volume = {101},
    number = {4},
    pages = {309--318},
    year = {2013},
    language = {English},
    doi = {10.1007/s00013-013-0569-1},
    url = {openaccess.city.ac.uk/id/eprint/13181/1/iyb.pdf},
    zbMATH = {6228473},
    Zbl = {1288.20004}
}

@article{zbMATH06548219,
 author = {Bachiller, David},
 title = {Counterexample to a conjecture about braces.},
 fjournal = {Journal of Algebra},
 journal = {J. Algebra},
 issn = {0021-8693},
 volume = {453},
 pages = {160--176},
 year = {2016},
 language = {English},
 doi = {10.1016/j.jalgebra.2016.01.011},
 zbMATH = {6548219},
 Zbl = {1338.16022}
}

@article{zbMATH00958514,
 author = {Burde, Dietrich},
 title = {Affine structures on nilmanifolds},
 fjournal = {International Journal of Mathematics},
 journal = {Int. J. Math.},
 issn = {0129-167X},
 volume = {7},
 number = {5},
 pages = {599--616},
 year = {1996},
 language = {English},
 doi = {10.1142/S0129167X96000323},
 zbMATH = {958514},
 Zbl = {0868.57034}
}

@article{zbMATH06430544,
 author = {Bachiller, David},
 title = {Classification of braces of order {{\(p^3\)}}},
 fjournal = {Journal of Pure and Applied Algebra},
 journal = {J. Pure Appl. Algebra},
 issn = {0022-4049},
 volume = {219},
 number = {8},
 pages = {3568--3603},
 year = {2015},
 language = {English},
 doi = {10.1016/j.jpaa.2014.12.013},
 zbMATH = {6430544},
 Zbl = {1312.81099}
}

@article{zbMATH06846323,
 author = {Bachiller, David},
 title = {Extensions, matched products, and simple braces},
 fjournal = {Journal of Pure and Applied Algebra},
 journal = {J. Pure Appl. Algebra},
 issn = {0022-4049},
 volume = {222},
 number = {7},
 pages = {1670--1691},
 year = {2018},
 language = {English},
 doi = {10.1016/j.jpaa.2017.07.017},
 zbMATH = {6846323},
 Zbl = {1437.20031}
}

@article{zbMATH06289322,
 author = {Ced{\'o}, Ferran and Jespers, Eric and Okni{\'n}ski, Jan},
 title = {Braces and the {Yang}-{Baxter} equation},
 fjournal = {Communications in Mathematical Physics},
 journal = {Commun. Math. Phys.},
 issn = {0010-3616},
 volume = {327},
 number = {1},
 pages = {101--116},
 year = {2014},
 language = {English},
 doi = {10.1007/s00220-014-1935-y},
 zbMATH = {6289322},
 Zbl = {1287.81062}
}

@manual{GAP4,
    organization = "The GAP~Group",
    title        = "{GAP -- Groups, Algorithms, and Programming,
                    Version 4.16.1}",
    year         = 2026,
    url          = "\url{https://www.gap-system.org}",
}

@article{zbMATH05118810,
 author = {Rump, Wolfgang},
 title = {Braces, radical rings, and the quantum {Yang}-{Baxter} equation.},
 fjournal = {Journal of Algebra},
 journal = {J. Algebra},
 issn = {0021-8693},
 volume = {307},
 number = {1},
 pages = {153--170},
 year = {2007},
 language = {English},
 doi = {10.1016/j.jalgebra.2006.03.040},
 zbMATH = {5118810},
 Zbl = {1115.16022}
}

@article{zbMATH06440465,
 author = {Rump, Wolfgang},
 title = {The brace of a classical group},
 fjournal = {Note di Matematica},
 journal = {Note Mat.},
 issn = {1123-2536},
 volume = {34},
 number = {1},
 pages = {115--145},
 year = {2014},
 language = {English},
 url = {siba-ese.unisalento.it/index.php/notemat/article/view/14423},
 zbMATH = {6440465},
 Zbl = {1344.14029}
}

@article{zbMATH08222139,
    author = {Meng, H. and Ballester-Bolinches, A. and Jim{\'e}nez-Seral, P.},
    title = {On a class of involutive {Yang}-{Baxter} groups},
    fjournal = {Journal of Algebra},
    journal = {J. Algebra},
    issn = {0021-8693},
    volume = {704},
    pages = {1--16},
    year = {2026},
    language = {English},
    doi = {10.1016/j.jalgebra.2026.05.004},
    zbMATH = {8222139}
}

@article{zbMATH06588430,
    author = {Ben David, Nir and Ginosar, Yuval},
    title = {On groups of {{\(I\)}}-type and involutive {Yang}-{Baxter} groups},
    fjournal = {Journal of Algebra},
    journal = {J. Algebra},
    issn = {0021-8693},
    volume = {458},
    pages = {197--206},
    year = {2016},
    language = {English},
    doi = {10.1016/j.jalgebra.2016.03.025},
    zbMATH = {6588430},
    Zbl = {1361.16026}
}

@article{zbMATH05706817,
    author = {Ced{\'o}, Ferran and Jespers, Eric and del R{\'{\i}}o, {\'A}ngel},
    title = {Involutive {Yang}-{Baxter} groups},
    fjournal = {Transactions of the American Mathematical Society},
    journal = {Trans. Am. Math. Soc.},
    issn = {0002-9947},
    volume = {362},
    number = {5},
    pages = {2541--2558},
    year = {2010},
    language = {English},
    doi = {10.1090/S0002-9947-09-04927-7},
    zbMATH = {5706817},
    Zbl = {1188.81115}
}

\end{document}